\documentclass{amsart}
\usepackage[T1]{fontenc}
\input{ts1enc.def}
\usepackage{amsmath,amssymb,amsthm,mathtools}
\usepackage{enumitem,xcolor}
\usepackage[colorlinks=true,linkcolor=blue!45!black,urlcolor=blue!45!black,citecolor=blue!45!black]{hyperref}
\usepackage[nameinlink,noabbrev]{cleveref}
\Crefname{introtheorem}{Theorem}{Theorems}
\crefformat{equation}{#2(#1)#3}
\newtheorem{introtheorem}{Theorem}
\newtheorem{theorem}{Theorem}[section]
\newtheorem{proposition}[theorem]{Proposition}
\newtheorem{lemma}[theorem]{Lemma}

\theoremstyle{remark}
\newcommand{\newword}[1]{\textbf{#1}}
\newcommand{\field}{\boldsymbol{\gamma}}

\newcommand{\Z}{\mathbb Z}
\newcommand{\N}{\mathbb N}
\newcommand{\R}{\mathbb R}
\newcommand{\depth}{\mathrm{depth}}
\newcommand{\wt}{\operatorname{wt}}

\newcommand{\qstart}{q_{\scriptscriptstyle\text{start}}}
\newcommand{\Qaccept}{Q_{\scriptscriptstyle\text{accept}}}
\title{Thompson's group $F$ is not automatic}

\author[J.\ Belk]{James Belk}
\address{University of Glasgow}
\email{jim.belk@glasgow.ac.uk}

\author[C.\ Bleak]{Collin Bleak}
\address{University of St Andrews}
\email{cb211@st-andrews.ac.uk}

\author[M.\ Johnson]{MJ Johnson}
\address{University of St Andrews}
\email{mj219@st-andrews.ac.uk}

\author[F.\ Matucci]{Francesco Matucci}
\address{Università di Milano--Bicocca}
\email{francesco.matucci@unimib.it}

\date{19 December 2026}
\hypersetup{pdftitle={Thompson's group F is not automatic}}
\usepackage{tikz}
\begin{document}
\begin{abstract}
We describe an AI-assisted proof that Thompson's group $F$ is not asynchronously automatic and hence is not automatic. More precisely, every regular language of normal forms for $F$ admits pairs of paths whose endpoints are adjacent but whose Hausdorff distance is arbitrarily large.  All of the results have been verified in Lean.

The proof is by contradiction.  Starting from a regular normal form with good fellow travelling, we use a finite automaton to construct families of 
paths in the Cayley graph that escape to infinity but have uniformly bounded excursions of
dyadic rationals. Using an amenable subgroup of~$F$, we obtain an invariant probability measure on the space of such families and show that almost all of them include paths with finite dyadic trajectories.  The excursion bounds then force these paths to visit only finitely many vertices, a contradiction.
\end{abstract}
\maketitle

\section*{Introduction}

In 1994, Rips asked whether R. Thompson's group $F$ is automatic~\cite[Problem~4.2]{Sap}, and the problem has since appeared on several problem lists \cite[Q. 4.2]{ClStTa} \cite[21.143]{KourovkaTwentyFirst}.  As Sapir mentions in \cite{Salaj}, the group $F$ has been shown to have several properties in common with those in the class of automatic groups: Brown and Geoghegan show that $F$ is of type $\mathrm{FP}_\infty$ in~\cite{BrGePaperOnF}, Guba and Sapir show that $F$ has a regular language of normal forms in~\cite{GuSaDehnFunctionF}, and Guba shows that $F$ has a quadratic Dehn function in~\cite{GubDehnFunctionFQuadratic}.  

Despite this positive evidence, this paper proves the following theorem.

\begin{introtheorem}\label{p123-main}
Thompson's group $F$ is not asynchronously automatic. In particular,
$F$ is not automatic.
\end{introtheorem}

Since the primary obstructions to automaticity mentioned above fail to settle the question for $F$, the proof of \Cref{p123-main} required new methods. A hope is that these may be applicable to other groups that resist the above approaches.

The proof of \Cref{p123-main} makes use of the fellow-traveller property of asynchronous automatic groups, which we now describe. If $G$ is a group and $S$ is a finite set of semigroup generators for $G$, let $S^*$ denote the set of all finite words over $S$ (not necessarily reduced), and let $\pi\colon S^*\to G$ be the canonical projection.  Given a set $L\subseteq S^*$, each word $w\in L$ determines a path $P_w$ in the (right) Cayley graph of $G$ starting at the identity.  A function $K\colon G\to \N$ is called a \newword{fellow-travelling bound} for $L$ if
\[
 d_{\rm H}(P_u,P_v)\le K\bigl(\pi(u)^{-1}\pi(v)\bigr)
 \qquad\text{for all }u,v\in L,
\]
where  $d_{\rm H}(P_u,P_v)$ is the Hausdorff distance between the two paths.  It follows from \cite[Theorem~7.2.8]{ECHLPT} that every boundedly asynchronous automatic structure on a group has a fellow-travelling bound.

Throughout the paper we will take $S = \{x_0, x_0^{-1}, x_1, x_1^{-1}\}$ to be the standard symmetric generating set for $F$, and we call a regular language $L \subseteq S^*$ a \newword{regular language of normal forms} for $F$ if it maps bijectively to $F$ under $\pi$. \Cref{p123-main} is then an easy consequence of the following result.

\begin{introtheorem}\label{p123-obstruction}
If $L\subseteq S^*$ is a regular language of normal forms for $F$, then $L$ has no fellow-travelling bound.
\end{introtheorem}

To see that \Cref{p123-main} follows from \Cref{p123-obstruction}, notice that if $F$ had an asynchronous automatic structure, then it would also have a boundedly asynchronous automatic structure with accepted language $L \subseteq S^*$~\cite[Theorems~7.3.3 and 7.2.4]{ECHLPT}. Then $F$ would also have an asynchronous automatic structure over a regular family of normal forms $L' \subseteq L$, with a fellow-travelling bound of the form $K(g) = C|g|$ for some constant $C > 0$~\cite[Theorems~7.3.2 and 7.2.8]{ECHLPT}.

This paper is organized as follows.  In \Cref{sec:FunctionsAndTrajectories} we introduce some basic definitions and terminology for Thompson's group $F$, paths, and dyadic trajectories.  In \Cref{p123-rays} we introduce excursion bounds for paths and show that an excursion-bounded path with finite dyadic trajectories visits only finitely many vertices in the Cayley graph.

The main proof of  \Cref{p123-obstruction} begins in \Cref{sec:path-fields}, where we suppose that there exists a regular language $L$ of normal forms for~$F$ and that $K\colon F\to \N$ is a fellow-travelling bound for~$L$.  We use this framework through the remainder of the paper to derive our contradiction.  Starting from $L$ and $K$, we prove an analogue of the pumping lemma for Thompson's group~$F$, and use it to construct an $F$-invariant space of families of paths that are excursion-bounded, fellow travel, and escape to infinity.

Finally, in \Cref{p123-recur} we construct a large amenable subgroup of $F$, which gives an invariant probability measure on our space of families of paths.  We then show that for almost every path family in this space, the path emanating from the identity vertex has finite dyadic trajectories.  Since our paths are excursion-bounded, such a path fails to escape to infinity, a contradiction.

\subsection*{Acknowledgments}
The second author wishes to gratefully acknowledge the support of Harri and Sarah Edwards for generous support towards AI usage.

The fourth author is a member of the Gruppo
Nazionale per le Strutture Algebriche, Geometriche e le loro Applicazioni
(GNSAGA) of the Istituto Nazionale di Alta Matematica (INdAM). Moreover, the fourth author gratefully acknowledges the support of the Università degli Studi di Milano-Bicocca (FA projects 2024-ATE-0423 and 2025-ATE-0301 ``Strutture Algebriche'').

\subsection*{AI use statement}

The results in this paper were obtained by ChatGPT 6.2 and 6.3 following suggestions of several possible approaches by the authors.  The manuscript has been prepared by the authors together with ChatGPT, and the authors take full responsibility for the contents of this paper. The results of the paper have also been verified in Lean 4.36.0~\cite{BBJM}.  

\section{Functions and trajectories}\label{sec:FunctionsAndTrajectories}

We use the real-line model of Thompson's group $F$ (see \cite[\S3.1]{Belk}), with generators
\[
 x_0(t)=t+1,\qquad x_1(t)=\begin{cases}
 t&t\le0,\\ 2t&0\le t\le1,\\ t+1&t\ge1 .
 \end{cases}
\]
We compose elements of $F$ from left to right, so $(fg)(t)=g(f(t))$.
Let $\Gamma$ denote the right Cayley graph of $F$ with respect to $S=\bigl\{x_0,x_0^{-1},x_1,x_1^{-1}\bigr\}$.
We write $|f|$ for the word length of $f\in F$ and
$d(f,g)=|f^{-1}g|$ for the distance between $f$ and $g$ in~$\Gamma$.

The set $\Z[1/2]$ of dyadic rationals is invariant under the action
of~$F$. The \newword{depth} of a dyadic rational $a/2^n$ in lowest
terms is $n$. Thus integers have depth zero, half-integers have
depth one, and so forth. It is easy to check that
\[
|s(t)-t|\leq 1 \qquad\text{and}\qquad \bigl|\depth\bigl(s(t)\bigr) - \depth(t)\bigr| \leq 1
\]
for any $s\in S$ and $t\in\Z[1/2]$.

We define the \newword{weight} of a dyadic rational $t$ by
\[
 \wt(t)=\max\bigl\{\depth(t),\bigl\lceil\hspace{0.083em} |t|\hspace{0.083em}\bigr\rceil\bigr\}.
\]
For each $R\in\N$, the dyadic rationals of weight at most $R$ are
precisely the multiples of $2^{-R}$ in $[-R,R]$, so there are only
finitely many of them.  The inequalities above imply that each
generator changes the weight by at most one.

A \newword{standard dyadic interval} in $\R$ is an interval of the form
\[
\biggl[\frac{a}{2^n},\frac{a+1}{2^n}\biggr]
\]
where $a\in\Z$ and $n\in\N$. We call $n$ the \newword{depth} of
the interval. The standard dyadic intervals of depth zero are the
\newword{integer intervals} $[m,m+1]$ for $m\in\Z$.

A \newword{dyadic subdivision} of $\R$ is a finite subdivision into
standard dyadic intervals and two rays of the form $(-\infty,-m]$
and $[n,\infty)$, where $m,n\in\N$.  Every element of $F$ maps the
pieces of some dyadic subdivision linearly onto the pieces of another.

We regard a finite or infinite path $\gamma$ in $\Gamma$ as a sequence
of vertices $(\gamma_0,\gamma_1,\ldots)$.  Its
\newword{label} is the word whose $i$th letter is
$\gamma_{i-1}^{-1}\gamma_i$ for $i\ge1$.  Paths with the same label are
left translates of one another.  For a finite word $w$ we
write $\ell(w)$ for its length and $w(t)$ for $\pi(w)(t)$.

The \newword{trajectory} of $t\in\R$ along $\gamma$ is the sequence
$t_i=\gamma_i(t)$. We say that $t$ has a \newword{finite trajectory}
along $\gamma$ if this sequence takes only finitely many distinct
values. The trajectory of a dyadic rational is called a
\newword{dyadic trajectory}.

If $s$ labels the edge from $\gamma_i$ to $\gamma_{i+1}$, then
$t_{i+1}=s(t_i)$. The trajectory of $t$ along $f\gamma$ is the
trajectory of $f(t)$ along $\gamma$, and reversing a finite path
reverses each trajectory.

The following lemma shows how the trajectory of a single dyadic
rational can control the behaviour of an entire integer interval.

\begin{lemma}\label{p123-interval}
Let $\gamma=(\gamma_0,\ldots,\gamma_n)$ be a path in $\Gamma$ and let
$t_0,\ldots,t_n$ be the trajectory of a dyadic rational along $\gamma$.
Suppose $t_0$ lies in the interior of an integer interval $[m,m+1]$
and $\depth(t_i)\ge\depth(t_0)$ for all $i$.  Then $\gamma_0^{-1}\gamma_i$ maps
$[m,m+1]$ linearly onto a standard dyadic interval of depth
$\depth(t_i)-\depth(t_0)$ for each $i$.
\end{lemma}
\begin{proof}
Put $f_i=\gamma_0^{-1}\gamma_i$, $I_i=f_i([m,m+1])$,
and $d_i=\depth(t_i)$. We proceed by induction on $i$,
the case $i=0$ being immediate.

Suppose the assertion holds for some $i<n$, and let
$s=\gamma_i^{-1}\gamma_{i+1}$. Since $I_i$ contains no
integer in its interior, $s$ has the form $t\mapsto 2^{-k}t+b$
on $I_i$ for some $k\in\{-1,0,1\}$ and $b\in\Z$.
Thus $f_{i+1}=f_i s$ maps $[m,m+1]$ linearly onto
$I_{i+1}=s(I_i)$.

Since $d_i\ge d_0>0$, we have $d_{i+1}=d_i+k$.
As $I_i$ is a standard dyadic interval of depth $d_i-d_0$
and $d_i-d_0+k=d_{i+1}-d_0\ge 0$, its image under $s$
is a standard dyadic interval of depth $d_{i+1}-d_0$,
as required.
\end{proof}

\section{Excursion-bounded paths}\label{p123-rays}

Let $C\ge0$. A finite or infinite path $\gamma$ in $\Gamma$ is
\newword{$\boldsymbol{C}$-excursion-bounded} if every dyadic
trajectory $(t_i)$ along $\gamma$ satisfies
\begin{equation}\label{p123-weight}
 \wt(t_j)\le \max\{\wt(t_i),\wt(t_k)\}+C
\end{equation}
whenever $i\le j\le k$. That is, a dyadic trajectory that starts and ends at points of small weight cannot pass through a point of arbitrarily large weight. A path is \newword{excursion-bounded} if it is $C$-excursion-bounded for some $C\ge0$.

Since each element of $F$ permutes the dyadic rationals, left
translation preserves the set of dyadic trajectories of a path.
Thus $C$-excursion-boundedness depends only on the label of the
path. It is also preserved by reversal, since reversing a finite
path reverses each trajectory.

\begin{proposition}\label{p123-finite}
Let $\gamma$ be an excursion-bounded infinite path in $\Gamma$.
If every dyadic rational has a finite trajectory along $\gamma$, then
$\gamma$ visits only finitely many vertices.
\end{proposition}

For the remainder of this section, let $\gamma=(\gamma_0,\gamma_1,\ldots)$
be an infinite path satisfying the hypotheses of
\Cref{p123-finite}, and choose $C$ such that $\gamma$
is $C$-excursion-bounded. Put
\[
 \mathcal R=\{t\in\Z[1/2] \mid \gamma_i(t)\in\Z
                  \text{ for infinitely many }i\}.
\]
The idea is to use the points of $\mathcal R$ to subdivide the real
line into intervals on each of which the maps $\gamma_i$ have only
finitely many distinct restrictions.

\begin{lemma}\label{p123-scarce}
For any finite set of integers, only finitely many dyadic rationals
have trajectories that visit this set infinitely often. Moreover,
$\mathcal R$ is locally finite.
\end{lemma}
\begin{proof}
Fix $R\in\N$.  Every integer in $[-R,R]$ has weight at most $R$.
By the excursion bound, any dyadic trajectory visiting such integers
infinitely often stays after its first such visit in the finite set
\[
 B_R=\{s\in\Z[1/2]\mid \wt(s)\le R+C\}.
\]
Since each $\gamma_i$ is injective, there can be at most $|B_R|$
such dyadic rationals.

Now let $a<b$ be dyadic rationals. Since $a$ and $b$ have
finite trajectories and each $\gamma_i$ is increasing, there
exists an $R\in\N$ such that $\gamma_i([a,b])\subseteq[-R,R]$
for all $i$. Thus every element of $\mathcal R\cap[a,b]$
has a trajectory that visits $\Z\cap[-R,R]$ infinitely
often. By the first assertion, $\mathcal R\cap[a,b]$ is
finite, so $\mathcal R$ is locally finite.
\end{proof}

\begin{lemma}\label{p123-gaps}
The set $\mathcal R$ is unbounded in both directions. For any two
consecutive elements $a<c$ of $\mathcal R$, only finitely many
distinct restrictions $\gamma_i|_{[a,c]}$ occur.
\end{lemma}
\begin{proof}
The idea is to show that each dyadic rational outside $\mathcal R$
lies in the interior of an interval whose endpoints belong to
$\mathcal R$ and whose images under the $\gamma_i$ are eventually
standard dyadic intervals.

Let $t\in\Z[1/2]\setminus\mathcal R$ and put
$d_i=\depth(\gamma_i(t))$. Then $r=\liminf_i d_i>0$.
Choose $N$ so that $d_N=r$ and $d_i\ge r$ for all $i\ge N$,
and let $I$ be the integer interval containing $\gamma_N(t)$
in its interior.

By \Cref{p123-interval}, for each $i\ge N$ the map
$\gamma_N^{-1}\gamma_i$ carries $I$ linearly onto a standard dyadic
interval of depth $d_i-r$. Since this interval has integer
endpoints infinitely often but never contains an integer
in its interior, the endpoints of $\gamma_N^{-1}(I)$ are
consecutive elements of $\mathcal R$. Thus every dyadic
rational outside $\mathcal R$ lies between consecutive
elements of $\mathcal R$, so $\mathcal R$ is unbounded
in both directions.

Now let $a<c$ be consecutive elements of $\mathcal R$.
Applying the above construction to any dyadic rational
$t\in(a,c)$ gives $\gamma_N^{-1}(I)=[a,c]$. For $i\ge N$,
the restriction $\gamma_i|_{[a,c]}$ is therefore determined
by $\gamma_N|_{[a,c]}$, $\gamma_i(a)$, and $\gamma_i(c)$.
Since $a$ and $c$ have finite trajectories, only finitely
many such restrictions occur.
\end{proof}

\begin{proof}[Proof of \Cref{p123-finite}]
Choose an integer $R\ge 3$ such that $|\gamma_i(0)|<R$ for
all $i$. By \Cref{p123-scarce,p123-gaps},
there exist $a,c\in\mathcal R$ with $a<0<c$ whose
trajectories visit $\Z\cap[-R,R]$ only finitely often.

Since $\gamma_i(c)>\gamma_i(0)>-R$ for all $i$, the trajectory of
$c$ visits integers greater than $R$ infinitely often.
Any return from such an integer to $[-R,R]$ must pass
through $R$, since each generator acts on $[R,\infty)$
by an integral translation of size at most one.
Thus $\gamma_i(c)>R$ eventually, and similarly $\gamma_i(a)<-R$
eventually.

Choose $N$ so that both inequalities hold for all $i\ge N$.
Then $\gamma_N^{-1}\gamma_i$ acts by translation on each of the rays
$(-\infty,\gamma_N(a)]$ and $[\gamma_N(c),\infty)$ for all $i\ge N$,
so $\gamma_i$ is determined by its restriction to $[a,c]$.
Since $\mathcal R\cap[a,c]$ is finite by
\Cref{p123-scarce}, applying \Cref{p123-gaps}
to each pair of consecutive elements shows that only
finitely many such restrictions occur.
Hence $\gamma$ visits only finitely many vertices.
\end{proof}

\section{An \texorpdfstring{$F$}{F}-invariant space of path fields}\label{sec:path-fields}
In this section we begin our proof of \Cref{p123-obstruction} via a contradiction.

Throughout the remainder of the paper, let us suppose that  $L\subseteq S^*$ is a regular language of normal forms for $F$, and suppose further by way of contradiction that $K\colon F\to\N$ is a fellow-travelling bound for~$L$.  Fix a
deterministic finite automaton $\mathcal A$ accepting $L$, with state
set $Q$, start state $\qstart$, and set of accept states $\Qaccept$.
We may assume that $\mathcal A$ is \newword{trim}, meaning that every
state lies on a path from $\qstart$ to an accept state.

Each path in $\mathcal A$ determines a path in $\Gamma$ with the same
label starting at any prescribed vertex. In particular, accepting paths
in $\mathcal A$ correspond bijectively to normal form paths starting
at the identity. Since the set of dyadic trajectories depends only on
the label, we can also speak of dyadic trajectories and
excursion-boundedness for paths in $\mathcal A$.

A \newword{path field} on $\Gamma$ is a family
$\field=(\gamma^f)_{f\in F}$ of infinite paths in $\Gamma$ with
$\gamma_0^f=f$ for each $f\in F$. Thus $\gamma_i^f$ denotes the
$i$th vertex of the path starting at $f$. Let $S^\omega$ denote the space
of infinite words over $S$. Taking labels of paths identifies the space of
path fields with $(S^\omega)^F$, and we equip the space of path fields with the corresponding product
topology. This space is compact and metrizable since $S$ is finite
and $F$ is countable. Convergence means eventual agreement on every
finite initial segment of the path from each fixed vertex.

There is a continuous left action of $F$ on path fields given by
\[
 (h\cdot\field)^f=h\gamma^{h^{-1}f}.
\]
In other words, we translate the entire field by $h$, so that
the path that started at $h^{-1}f$ now starts at $f$.

\begin{proposition}\label{p123-space}
There is a nonempty closed $F$-invariant space $\Omega$ of path fields
on $\Gamma$ such that for every $\field\in\Omega$ the following hold.
\begin{enumerate}[label=\textup{(\roman*)},ref=\thetheorem\textup{(\roman*)}]
\item\label[proposition]{p123-space-departure} Each path in $\field$ eventually leaves every finite subset of $F$.
\item\label[proposition]{p123-space-excursion} Each path in $\field$ is $\bigl(|Q|^2+2\bigr)$-excursion-bounded.
\item\label[proposition]{p123-space-match} For all $f,g\in F$,
\[
 d_{\rm H}(\gamma^f,\gamma^g)\le K(f^{-1}g).
\]
\end{enumerate}
\end{proposition}

For the remainder of this section put $C=|Q|^2+2$. To construct
the desired path fields, we will translate and reverse normal form
paths so that they all end at a common vertex, and then let this
vertex tend to infinity. To obtain $C$-excursion-bounded paths in
the limit, we need to control the final segments of the original
normal form paths.

For each state $q\in Q$, let
\[
 F_q=\{\pi(w) \mid w\text{ labels a path from }\qstart\text{ to }q\}.
\]
Note that $F$ is the disjoint union of the sets $F_q$ for $q\in\Qaccept$, but $F_q$ is defined even if $q$ is not an accept state.

A state $q\in Q$ is \newword{exceptional} if some finite path in
$\mathcal A$ starting at $q$ is not $C$-excursion-bounded. Any state
from which an exceptional state can be reached is itself exceptional.
Thus once a path reaches a nonexceptional state, all subsequent
states are nonexceptional.

Let
\[
 E=\bigcup_{q\text{ exceptional}} F_q.
\]
Whenever an accepting path visits an exceptional state, the
corresponding vertex of the normal form path lies in $E$. Thus if
a normal form path starts outside a ball disjoint from $E$ and ends
deep inside it, a long final segment is $C$-excursion-bounded.

Our goal is to find arbitrarily large balls disjoint from $E$.
We will show that for each exceptional state $q$ there is a nonempty
open interval on which no nontrivial element of $F_q^{-1}F_q$ is
supported. A counting argument will then give the desired balls.

In the following lemma we look for closed subpaths in the automaton,
as in the proof of the pumping lemma for regular languages.  Here we find two such subpaths,
allowing us to replace $axbyc$ by $ax^nby^nc$ for any $n\ge0$,
as in the pumping lemma for context-free languages.

\begin{lemma}[Pumping lemma for $F$]\label{p123-pump}
Let $q\in Q$ be an exceptional state. Then there is a path in
$\mathcal A$ from $q$ to an accept state with label $axbyc$ such that
\begin{enumerate}[label=\textup{(\roman*)}]
\item $x$ and $y$ label nonempty closed subpaths, and
\item there is a closed interval or ray $J$ such that $b$ and $xby$
      fix $J$ pointwise and $x(J)\subsetneq J$.
\end{enumerate}
\end{lemma}
\begin{proof}
By exceptionality and trimness, there is a path in $\mathcal A$ from
$q$ to an accept state that is not $C$-excursion-bounded.  Let $w$
be its label and $q_n$ the state after $n$ transitions.  Choose a
dyadic trajectory $(t_n)$ along this path that violates the excursion
bound \cref{p123-weight} at indices $i<j<k$.

\smallskip\noindent
\textit{Case 1:}
Suppose first that $\wt(t_j)=\depth(t_j)$, and put
$d_n=\depth(t_n)$ for each~$n$. Then
\[
  d_j>\max\{d_i,d_k\}+|Q|^2+2.
\]
For each of the $|Q|^2+1$ levels
$r\in\{d_j-|Q|^2,\ldots,d_j\}$, let $[i_r,k_r]$ be the
maximal interval of consecutive indices containing $j$
on which $d_n\ge r$. Since $r>\max\{d_i,d_k\}$ and
successive terms of $(d_n)$ differ by at most one, we have
$i<i_r\le j\le k_r<k$ and $d_{i_r}=d_{k_r}=r$.

By the pigeonhole principle, two levels $l<h$ have the
same pair of entry and exit states $(q_{i_r},q_{k_r})$.
Since $i_l<i_h\le k_h<k_l$, cutting the path at
$i_l,i_h,k_h,k_l$ gives a factorization $w=axbyc$
in which $x$ and $y$ label nonempty closed subpaths.

\begin{center}
\begin{minipage}{0.96\linewidth}\centering
\begin{tikzpicture}[x=1cm,y=1cm,font=\small]
\definecolor{a123}{HTML}{075D62}
\definecolor{b123}{HTML}{1E3D69}
\fill[a123!7] (1,0) rectangle (10.4,1.57);
\fill[b123!9] (3.4,0) rectangle (8,1.57);
\draw[gray] (-.25,0)--(11.65,0);
\draw[very thick,a123] (.5,-.35)--(1,0)--(3.4,1.04);
\draw[very thick,b123] (3.4,1.04)--(4.35,1.04)--(5.5,1.67)--(6.7,1.04)--(8,1.04);
\draw[very thick,a123] (8,1.04)--(10.4,0)--(10.9,-.35);
\foreach \p/\q/\r in {1/i_l/0,3.4/i_h/1.04,8/k_h/1.04,10.4/k_l/0}{
  \draw[gray,dashed] (\p,-.08)--(\p,1.73);
  \fill (\p,\r) circle (1.7pt);
  \node[below] at (\p,-.05) {$\q$};}
\node[above] at (5.5,1.67) {$j$};
\foreach \p/\q in {0.35/a,2.2/x,5.7/b,9.2/y,11.05/c}
  \node[fill=white,inner sep=2pt] at (\p,.32) {$\q$};
\node[left] at (.7,1.04) {$h$};
\node[left] at (.7,0) {$l$};
\end{tikzpicture}

\small The two cuts on the way up have the same state, as do the
two cuts on the way down.  The middle word $b$ may be empty.
\end{minipage}
\end{center}

Let $J=[0,1]$. For each level $r$, the steps entering
and leaving $[i_r,k_r]$ increase and decrease depth,
respectively, so they are labelled $x_1^{-1}$ and $x_1$.
Thus $t_{i_r},t_{k_r}\in(0,1)$.

By \Cref{p123-interval}, the words $b$, $xby$, and $x$ map
$J$ linearly onto standard dyadic intervals of depths $0$, $0$,
and $h-l$, respectively.  Each image meets $(0,1)$, so $b$ and
$xby$ fix $J$ pointwise and $x(J)\subsetneq J$.

\smallskip\noindent
\textit{Case 2:}
Suppose instead that $\wt(t_j)=\lceil |t_j|\rceil$, and
put $d_n=\lceil |t_n|\rceil$ for each~$n$. Again, successive
terms of $(d_n)$ differ by at most one and
\[
  d_j>\max\{d_i,d_k\}+|Q|^2+2.
\]
As in Case~1, we obtain two levels $l<h$ with the same
pair of entry and exit states and a corresponding
factorization $w=axbyc$.

Throughout $[i_l,k_l]$ we have $d_n\ge l\ge3$, so $|t_n|>2$.
Since each step changes position by at most one, all these points
lie on the same ray $J$, either $[2,\infty)$ or $(-\infty,-2]$.
Each generator acts on $J$ by an integral translation, so in the
coordinate $|t|$ the displacement at each step is $d_{n+1}-d_n$.

For $r\in\{l,h\}$ the displacement from $i_r$ to any
$n\in[i_r,k_r]$ is $d_n-r\ge0$.  Thus every point of $J$ follows
the same translations and remains in $J$.  The total displacements
for $b$, $xby$, and $x$ are $0$, $0$, and $h-l$, respectively.
Hence $b$ and $xby$ fix $J$ pointwise and $x(J)\subsetneq J$.
\end{proof}

It follows from the conclusions of \Cref{p123-pump} that
\begin{equation}\label{p123-return}
 (x^nby^k)|_J=x^{n-k}|_J
 \qquad(0\le k\le n).
\end{equation}
Indeed, since $x(J)\subseteq J$ and both $b$ and $xby$ fix $J$ pointwise,
$y$ agrees with $x^{-1}$ on $x(J)$.  Thus $b$ fixes $x^n(J)$
pointwise and each subsequent application of $y$ undoes one
application of $x$.  

\begin{lemma}\label{p123-thin}
For every exceptional state $q\in Q$ there exists a nonempty open
interval $J_q$ such that no nontrivial element of $F_q^{-1}F_q$
is supported on $J_q$.
\end{lemma}
\begin{proof}
The idea is to pump two normal form paths simultaneously, keeping
the relative position of their endpoints fixed. The fellow-travelling
bound then forces the paths to remain uniformly close, even as the
number of repetitions tends to infinity.

Choose $a,x,b,y,c$ and $J$ as in \Cref{p123-pump}.
Since $x(J)\subsetneq J$, we can choose a nonempty open
interval $J_q$ such that $a(J_q)\subseteq J\setminus x(J)$.  Suppose $r_1,r_2$ label paths from $\qstart$ to $q$ and
$\pi(r_1)^{-1}\pi(r_2)$ is nontrivial and supported on $J_q$.
Then
\[
  f=\pi(r_1a)^{-1}\pi(r_2a)
\]
is nontrivial and supported on $J\setminus x(J)$.
In particular, $f(J)=J$ and $f$ fixes $x(J)$ pointwise.

For each $n\in\N$, both words
\[
  z_j=r_jax^nby^nc,\qquad j=1,2,
\]
belong to $L$. By \cref{p123-return}, $x^nby^n$ fixes
$J$ pointwise and hence commutes with $f$. Thus
$\pi(z_1)^{-1}\pi(z_2)=\pi(c)^{-1}f\pi(c)=h$, say,
independently of $n$. Since $K$ is a fellow-travelling bound for $L$,
\[
  d_{\rm H}(P_{z_1},P_{z_2})\le K(h),
\]
where $P_w$ denotes the path starting at the identity
with label $w$.

We now examine where the end of the $x^n$ portion of $P_{z_1}$
can lie relative to $P_{z_2}$.
Every vertex of $P_{z_2}$ lies within distance
\[
  M=\max\{\ell(r_2a),\ell(x),\ell(b),\ell(y),\ell(c)\}
\]
of a vertex $\pi(r_2aw)$ with $w=x^i$ or $w=x^nby^k$
for some $0\le i,k\le n$. Applying the Hausdorff bound
to the vertex $\pi(r_1ax^n)$ of $P_{z_1}$, we obtain
such a word $w_n$ satisfying
\[
  |\pi(x)^{-n}f\pi(w_n)|
  =d\bigl(\pi(r_1ax^n),\pi(r_2aw_n)\bigr)
  \le K(h)+M.
\]
Since the ball of radius $K(h)+M$ about the identity is finite,
 $\pi(x)^{-n}f\pi(w_n)=g$
for some fixed $g\in F$ and infinitely many $n$.
For each such $n$, the word $w_n$ agrees on $J$ with
a power $x^{s_n}$ by \cref{p123-return}, so
$x^ng=fx^{s_n}$ on $J$.

Choose two such indices $m<n$. On $J$ we have
\[
  fx^{s_n}=x^ng=x^{n-m}fx^{s_m}=x^{n-m+s_m},
\]
since $f$ fixes $x^{n-m}(J)\subseteq x(J)$ pointwise.
Taking images of $J$ gives $x^{s_n}(J)=x^{n-m+s_m}(J)$.
Since the sets $x^k(J)$ are strictly nested, we have
$s_n=n-m+s_m$, so $f$ fixes $J$ pointwise, a contradiction.
\end{proof}

\begin{lemma}\label{p123-cover}
For every $R\ge0$, infinitely many balls of radius $R$ in $\Gamma$
are disjoint from $E$.
\end{lemma}
\begin{proof}
The ball of radius $R$ about $g$ meets $E$ if and only if
$g$ belongs to one of the finitely many translates $F_qh$
with $q$ exceptional and $|h|\le R$. Write these as
$A_1,\ldots,A_n$, where $A_i=F_{q_i}h_i$. We may assume
$n\ge1$.

By \Cref{p123-thin}, no nontrivial element of
\[
  A_i^{-1}A_i=h_i^{-1}F_{q_i}^{-1}F_{q_i}h_i
\]
is supported on $J_i=h_i(J_{q_i})$. Shrinking the $J_i$
if necessary, we may assume they are pairwise disjoint.
For each $i$, choose a nontrivial element $f_i\in F$ supported on $J_i$.

Let $m$ be a positive integer.
Since the $f_i$ have disjoint supports and infinite order,
the products
\[
  f_1^{e_1}\cdots f_n^{e_n},\qquad 0\le e_i<m,
\]
give $m^n$ distinct elements of $F$. For fixed values of
the other exponents, at most one choice of $e_i$ gives
an element of $A_i$, since otherwise $A_i^{-1}A_i$ would
contain a nontrivial power of $f_i$. Thus each $A_i$
contains at most $m^{n-1}$ of the products, leaving at
least $m^n-nm^{n-1}$ outside their union. This tends to
infinity as $m\to\infty$.
\end{proof}

\begin{proof}[Proof of \Cref{p123-space}]
The idea is to construct paths from every vertex of $\Gamma$
to a common destination $h\in F$, and then let $h$ tend
to infinity.

For each $f\in F$, take the normal form path from the
identity to $h^{-1}f$, translate it on the left by $h$,
and reverse it. The resulting paths $\eta_h^f$ from $f$
to $h$ satisfy
\[
  d_{\rm H}(\eta_h^f,\eta_h^g)
  \le K\bigl((h^{-1}f)^{-1}(h^{-1}g)\bigr)
  =K(f^{-1}g)
\]
since $K$ is a fellow-travelling bound for $L$.  To pass to a limit, we need to control when the paths can visit
a given finite set, uniformly in $h$. This will ensure that the
limiting paths escape to infinity and will allow us to preserve
the fellow-travelling bound.

We claim that for fixed $f\in F$ and finite $B\subseteq F$,
there are only finitely many times at which $\eta_h^f$
can visit $B$, independently of $h$. Indeed, if $\eta_h^f$
visits $v\in B$ at time $j$, reversing its first $j$ edges
gives a path whose label represents $v^{-1}f$ and is a
suffix of a normal form. For each state $q\in Q$, at most
one such word labels a path from $q$ to an accept state,
since otherwise prepending a fixed word leading from
$\qstart$ to $q$ would give two normal forms for the same
element. Thus there are at most $|Q|\cdot|B|$ possible visit times $j$.

For each $N\in\N$, let $\Omega_N$ consist of all path
fields $\field$ for which there exists an $h\in F$ such
that, for every $|f|\le N$, the paths $\gamma^f$ and
$\eta_h^f$ share a $C$-excursion-bounded initial segment
of length $N$. These sets are nested and closed, since
membership in $\Omega_N$ depends on only finitely many
initial segments.

By \Cref{p123-cover}, we can choose a ball of radius
$2N$ about some $h^{-1}$ disjoint from both $E$ and the
identity. For $|f|\le N$, the normal form path to $h^{-1}f$
has length greater than $N$ and its last $N$ edges lie
in this ball. The corresponding segment of the accepting
path starts at a nonexceptional state and is therefore
$C$-excursion-bounded. Thus the first $N$ edges of each
such $\eta_h^f$ are $C$-excursion-bounded. Extending these initial segments
arbitrarily gives a path field in $\Omega_N$.

By compactness, $\Omega=\bigcap_{N\in\N}\Omega_N$ is
nonempty and closed. By construction, each $\field\in\Omega$
satisfies~\textup{(ii)}, and every finite collection of
initial segments of its paths is realized by the $\eta_h^f$
for some common destination $h$. These properties
characterize $\Omega$ and are invariant under left
translation, since $a\eta_h^f=\eta_{ah}^{af}$ and left
translation preserves excursion bounds.

Now let $\field\in\Omega$. The bound on visit times
established above carries over to each $\gamma^f$,
proving~\textup{(i)}. To prove~\textup{(iii)}, let $B$
be the ball of radius $K(f^{-1}g)$ about a vertex $v$
of $\gamma^f$. Choose initial segments of $\gamma^f$
and $\gamma^g$ long enough to include $v$ on the first
and all possible visit times of $\eta_h^g$ to $B$ on
the second. Choose $h$ realizing both segments.
By the Hausdorff bound above, $\eta_h^g$ meets $B$,
so $\gamma^g$ meets $B$ as well. The same argument in
the other direction, with the same radius, proves~\textup{(iii)}.
\end{proof}

\section{Recurrence on the dyadics}\label{p123-recur}

Let $\Omega$ be as in \Cref{p123-space}. Our goal in
this section is to prove the following proposition.

\begin{proposition}\label{p123-point}
There exists a path field $\field\in\Omega$ such that every dyadic rational has a finite trajectory along $\gamma^{\mathrm{id}}$.
\end{proposition}

To see how this implies \Cref{p123-obstruction}, observe that
$\gamma^{\mathrm{id}}$ is excursion-bounded by
\Cref{p123-space-excursion}. Thus \Cref{p123-finite}
implies that $\gamma^{\mathrm{id}}$ visits only finitely many vertices,
contradicting \Cref{p123-space-departure}.

To prove \Cref{p123-point}, we first construct an amenable
subgroup $H$ of $F$ with prescribed local behaviour at each dyadic
rational. Since $H$ acts continuously on the nonempty compact space
$\Omega$, there exists an $H$-invariant Borel probability measure
$\mu$ on $\Omega$. We will show that the conclusion of
\Cref{p123-point} holds for $\mu$-almost every
$\field\in\Omega$.

For $f\in F$ and $t\in\R$, let $f'_+(t)$ denote the right-hand slope of $f$ at $t$.

\begin{lemma}\label{p123-amen}
Thompson's group $F$ has an amenable subgroup $H$ such that
for every $t\in\Z[1/2]$ there exists an $h\in H$ with
$h(t)=t$ and $h'_+(t)=2$.
\end{lemma}
\begin{proof}
We construct a copy of the infinite iterated wreath product
${}^{\infty}(\wr\Z)$ considered by Brin~\cite{BrinAmenable}
and Bleak~\cite{BleMinNonsolv}. The key is to choose
standard dyadic intervals as fundamental domains, so that
rescaling them to $[0,1]$ reduces dyadic depth.

Let $b\in F$ be the homeomorphism supported on $[0,1]$
that maps the intervals $[0,1/4]$, $[1/4,1/2]$, and
$[1/2,1]$ linearly onto $[0,1/2]$, $[1/2,3/4]$, and
$[3/4,1]$, respectively. Put $I=[1/4,1/2]$. The intervals
$b^k(I)$ for $k\in\Z$ are standard dyadic intervals with
pairwise disjoint interiors whose union is $(0,1)$, and
$b$ maps each linearly onto the next.

Let $G_1=\langle b\rangle$ and, for each $n\ge1$, let
$G_{n+1}$ be generated by $b$ and a copy of $G_n$ linearly
rescaled to $I$. Conjugating this copy by powers of $b$
gives copies of $G_n$ on the intervals $b^k(I)$.
These generate their direct sum, with $b$ shifting the
summands, so $G_{n+1}\cong G_n\wr\Z$. It follows by induction
that $G_1\le G_2\le\cdots$ and that each $G_n$ is solvable.
Consequently, their union $G$ contains a linearly rescaled copy of itself
on each $b^k(I)$.

We claim that every dyadic rational $t\in[0,1)$ is fixed
by some element of $G$ with right-hand slope two at $t$.
We proceed by induction on $\depth(t)$. For $t=0$ we can
take $b$. Otherwise, choose $b^k(I)=[u,v]$ with $u\le t<v$.
Since $[u,v]$ is a standard dyadic interval of positive
depth, $(t-u)/(v-u)$ has strictly smaller depth than $t$.
Rescaling the element given by induction to $[u,v]$
proves the claim.

Finally, let $H=\langle G,x_0\rangle$. Since $x_0$ is
translation by one, $H$ contains a translated copy of $G$
on every integer interval, so the claim extends to all
of $\Z[1/2]$. Moreover, $H$ is the ascending union of the
solvable groups $\langle G_n,x_0\rangle\cong G_n\wr\Z$
and is therefore amenable.
\end{proof}

We now introduce a cocycle that measures the discrepancy between
the change in depth of a dyadic rational and the change predicted
by the slope. Define $c\colon F\times\Z[1/2]\to\Z$ by
\[
 c(g,t)=\depth(g(t))-\depth(t)+\log_2 g'_+(t).
\]
By the chain rule for right derivatives, $c$ is a $1$-cocycle, i.e.,
\[
 c(gh,t)=c(g,t)+c(h,g(t))
\]
for all $g,h\in F$ and $t\in\Z[1/2]$.

For each $g\in F$, we have $c(g,t)=0$ for all but finitely many
$t\in\Z[1/2]$. Indeed, if we choose domain and range dyadic
subdivisions for $g$, then $c(g,t)$ can be nonzero only at the
endpoints of the domain subdivision. On the other hand,
\Cref{p123-amen} ensures that for every $t\in\Z[1/2]$ there
is an $h\in H$ fixing $t$ with $c(h,t)=1$.

In \Cref{p123-limit} we use the first property to take limits
of the cocycle along infinite dyadic trajectories.  The second will
allow us to show that such trajectories occur with probability zero.

\begin{lemma}\label{p123-limit}
Let $\field\in\Omega$ and $t\in\Z[1/2]$.  If $t$ has an infinite
trajectory along $\gamma^{\mathrm{id}}$, then it has an infinite
trajectory along every path in $\field$.  Moreover, the limit
\[
  \lim_{i\to\infty}c(\gamma_i^f,t)
\]
exists and is independent of $f\in F$.
\end{lemma}
\begin{proof}
Suppose $t$ has an infinite trajectory along $\gamma^{\mathrm{id}}$.
Then $\gamma_i^{\mathrm{id}}(t)$
eventually leaves every finite set. Indeed, if some $s$
occurred infinitely often, \Cref{p123-space-excursion}
would bound the weight between any two occurrences by
$\wt(s)+|Q|^2+2$, forcing the trajectory to be finite.
By the cocycle identity, $c(\gamma_i^{\mathrm{id}},t)$
can change only when the trajectory visits one of the finitely many
dyadic rationals $u$ for which $c(s,u)\ne0$ for some $s\in S$.
Thus $c(\gamma_i^{\mathrm{id}},t)$ eventually stabilizes at some
integer $J$.

For each $f\in F$, \Cref{p123-space-match}
allows us to write $\gamma_i^f=\gamma_{j_i}^{\mathrm{id}}g_i$
with $|g_i|\le K(f)$. By \Cref{p123-space-departure},
$\gamma_i^f$ eventually leaves every finite set. Since there
are only finitely many possible $g_i$, we have $j_i\to\infty$. Thus
$\gamma_i^f(t)=g_i(\gamma_{j_i}^{\mathrm{id}}(t))$ also
eventually leaves every finite set. Moreover,
\[
  c(\gamma_i^f,t)
  =c(\gamma_{j_i}^{\mathrm{id}},t)
   +c(g_i,\gamma_{j_i}^{\mathrm{id}}(t))
  \longrightarrow J,
\]
since the second term eventually vanishes.
\end{proof}

\begin{proof}[Proof of \Cref{p123-point}]
Let $H$ be as in \Cref{p123-amen}, and let $\mu$ be
an $H$-invariant Borel probability measure on $\Omega$.
Fix $t\in\Z[1/2]$, and let $E_t$ be the set of $\field\in\Omega$
for which $t$ has an infinite trajectory along
$\gamma^{\mathrm{id}}$. This set is Borel, since having
at least $n$ distinct values is an open condition for
each $n$. We will show that $\mu(E_t)=0$.

For $\field\in E_t$, let $J(\field)$ denote the common limit
given by \Cref{p123-limit}.  This defines a measurable function
on $E_t$, since each $c(\gamma_i^{\mathrm{id}},t)$ depends only
on a finite initial segment of $\gamma^{\mathrm{id}}$.

Choose $h\in H$ with $h(t)=t$ and $h'_+(t)=2$.
For $\field\in E_t$, the path from the identity in $h^{-1}\cdot\field$
is $h^{-1}\gamma^h$, along which $t$ has the same trajectory as
along $\gamma^h$.  This trajectory is infinite by \Cref{p123-limit},
so $h^{-1}E_t\subseteq E_t$.
Since $h^{-1}$ also fixes $t$, the same argument gives
$hE_t\subseteq E_t$, so $E_t$ is $h$-invariant.
Since $c(h^{-1},t)=-1$, the cocycle identity gives
\[
  J(h^{-1}\cdot\field)
  =\lim_{i\to\infty}c(h^{-1}\gamma_i^h,t)
  =J(\field)-1.
\]
By $h$-invariance of $\mu$, the pairwise disjoint sets
$J^{-1}(n)$ for $n\in\Z$ all have the same measure,
which must therefore be zero. Thus $\mu(E_t)=0$,
and the result follows from the countability of $\Z[1/2]$.
\end{proof}

\bibliographystyle{belkplain}
\bibliography{belkrefs}

\end{document}